\documentclass[11pt]{article}

\usepackage{tikz}
\usepackage{amsmath, amssymb, amsthm}
\usepackage{t1enc}
\usepackage[utf8]{inputenc}
\usepackage[english]{babel}
\usepackage[a4paper]{geometry}

\title{New results on identifying codes in generalized quadrangles}

\date{}

\author{\'Akos Beke\thanks{Department of Mathematics, ELTE E\"otv\"os Lor\'and University,
		Savaria University Centre, Károlyi Gáspár tér 4., 9700 Szombathely, Hungary,
		e-mail address: beke.akos@sek.elte.hu}}

\newtheorem{theorem}{Theorem}[section]
\newtheorem{lemma}[theorem]{Lemma}

\newtheorem{proposition}[theorem]{Proposition}

\theoremstyle{definition}
\newtheorem{definition}[theorem]{Definition}

\newcommand{\E}[0]{\mathbb{E}}

\newcommand{\PG}[0]{\mathrm{PG}}

\newcommand{\GQ}[0]{\mathrm{GQ}}

\begin{document}

\maketitle
	
\begin{abstract}
	We study identifying codes in collinearity and incidence graphs of generalized quadrangles.
	We first generalize a lower bound of Gravier et al. Applying this result, we improve known
	lower bounds on the identifying numbers of collinearity graphs in two parameter ranges. We also
	establish new upper bounds in two further cases. Finally, we obtain upper and lower bounds on
	the identifying numbers of incidence graphs of generalized quadrangles.
\medskip

\medskip

\end{abstract}

\section{Introduction}

\begin{definition}
Let $G$ be a finite simple connected graph. We call $D\subseteq V$ a \emph{dominating set}
if $\forall v\in V:N[v]\cap D\ne\emptyset$.
The minimum size of a dominating set is called \emph{domination number} and is
denoted by $\gamma(G)$.
\end{definition}

\begin{definition}
	Let $G$ be a finite simple connected graph.
	We call $C\subseteq V$ a \emph{separating set} if
	\[\forall v\ne u\in V\ :\ N[v]\cap C\ne N[u]\cap C.\]
	We call $C\subseteq V$ an \emph{identifying code}
	if $C$ is both a dominating set and a separating set.
	The minimum size of an identifying code is called \emph{identifying number}, and it is
	denoted by $\gamma^{ID}(G)$.
	We call two distinct vertices $u$ and $v$ \emph{twins} if $N[v]=N[u]$. In this case $N[v]\cap C=N[u]\cap C$,
	for every $C\subseteq V$, thus such a graph has no identifying code. The graph is called
	\emph{twin-free} if it has no twin vertices.
\end{definition}

The concept of identifying codes was introduced by Karpovsky, Chakrabarty and Levitin
in \cite{IdCodesKapr}. In this paper we investigate the identifying codes in the
collinearity and the point-line incidence graphs of generalized quadrangles.
The collinearity graphs have previously been studied in \cite{GravIdentCode,IdCodesGeQuad}.
In some cases, we improve the lower and the upper bounds on the identifying number of
the collinearity graphs.

Related works include studies of dominating sets in designs, generalized quadrangles and projective
planes \cite{Goldberg,HLH,HN}, as well as the metric dimension of affine planes, biaffine
planes and generalized quadrangles \cite{MetDimAffBiaffGenQuad}.

\section{A general lower bound}
Gravier et al. proved the following lower bound for identifying codes in \cite{GravIdentCode}.

\begin{proposition}\label{GravierLowerBoundIdCode}
	If $G=(V,E)$ is a twin-free graph with maximum degree $k$, $C$ is an identifying code of
	$G$ and $k\ge|C|+1$, then
	\[|V|\le\frac{|C|^2}6+\frac{(2k+5)|C|}6.\]
\end{proposition}
We will generalize this bound in the following proposition:

\begin{proposition}\label{GeneralLowerBoundIdCodes}
	If $G=(V,E)$ is a twin-free graph with maximum degree $k$, $C$ is an identifying code,
	$c=|C|$, then for every natural number $m$,
	\[m|V|-\sum_{i=1}^{m-1}(m-i){c \choose i}\le c(k+1).\]
\end{proposition}

\begin{proof}
	Let $C=\{v_1, v_2, \dots, v_c\}$ be an identifying code,
	\[a_i=|\{u\in V\ :\ |N[u]\cap C|=i\}|,\]
	and
	\[f(u,v)=\begin{cases}
		1, & \text{if $u$ and $v$ are adjacent or } u=v,\\
		0, & \text{otherwise}.
	\end{cases}\]
	Then for any two distinct vertices $u$ and $v$
	\[(f(v_1,u), f(v_2,u), \dots,  f(v_c,u))\ne(f(v_1,v), f(v_2,v), \dots,  f(v_c,v)).\]
	Thus $a_i\le {c\choose i}$ $(0\le i\le c)$, $a_0=0$, since $C$ is a dominating set,
	and $a_i=0$, if $i>c$.
	If we double count the set
	\[\{(v,w)\ :\ v\in C, w\in N[v]\},\]
	we get
	\[c(k+1)\ge\sum_{i=1}^{k+1}ia_i\ge
	m\left(|V|-\sum_{i=1}^{m-1}a_i\right)+\sum_{i=1}^{m-1}ia_i\]
	\[=m|V|-\sum_{i=1}^{m-1}(m-i)a_i\ge m|V|-\sum_{i=1}^{m-1}(m-i){c \choose i}.\]
\end{proof}

As a corollary, by substituting $m=3$, we have 
\[3|V|-2{c \choose 1}-{c \choose 2}\le c(k+1),\]
which is equivalent to Proposition \ref{GravierLowerBoundIdCode}.

\section{Generalized quadrangles}

\begin{definition}
	Let $s$ and $t$ be positive integers. We call a $(\mathcal P, \mathcal L, \mathcal I)$
	incidence structure a \emph{generalized quadrangle} if 
	\begin{itemize}
		\item every line is incident with $s+1$ points and two distinct lines have at most one common point,
		\item every point is incident with $t+1$ lines and two distinct points have at most one common line,
		\item if a point $P$ does not lie on a line $a$, then there is a unique line $b$ and a unique point
		$Q$ such that $P\mathcal I b$, $Q\mathcal I b$ and $Q\mathcal I a$.
	\end{itemize}
	We call $(s,t)$ the order of the generalized quadrangle, and we denote a generalized quadrangle with
	order $(s,t)$ by \emph{$\GQ(s,t)$}.
\end{definition}

\begin{proposition}[\cite{KissSzonyiBook} Lemma 10.21.]
	A generalized quadrangle with order $(s,t)$ has $(st+1)(s+1)$ points and $(st+1)(t+1)$ lines.
\end{proposition}


We define some of the known constructions of generalized quadrangles.


\begin{proposition}[\cite{KissSzonyiBook} Example 10.16.]
	Let $\mathcal U$ be a non-singular Hermitian variety in $\PG(n,q^2)$, where $n=3$ or $4$.
	Let $\mathcal P$ and $\mathcal L$ be the sets of points and lines contained in $\mathcal U$. Then
	($\mathcal P, \mathcal L$) is a generalized quadrangle 
	with order
	\begin{itemize}
		\item $(s,t)=(q^2,q)$, if $n=3$,
		\item $(s,t)=(q^2,q^3)$, if $n=4$.
	\end{itemize}
	We denote these generalized quadrangles by $\mathcal U(n,q^2)$.
\end{proposition}

\begin{proposition}[\cite{KissSzonyiBook} Example 10.18.]
	Let $\Pi$ be a projective plane in $\PG(3,q)$, where $q$ is a power of $2$ and let $\mathcal O$
	be a hyperoval in $\Pi$. Let $\mathcal P$ be the set of points of the affine space
	$\PG(3,q)\setminus\Pi$,	and let $\mathcal L$ be the set of those lines of $\PG(3,q)\setminus\Pi$
	whose projective completions intersect $\Pi$ in a point of $\mathcal O$. Then
	($\mathcal P, \mathcal L$) is a generalized
	quadrangle with order $(q-1,q+1)$. We denote these generalized quadrangles by
	$\mathcal T_2^*(\mathcal O)$.
\end{proposition}

\section{Collinearity graphs of generalized quadrangles}

\begin{definition}
	The collinearity graph of a $\GQ(s,t)$ is the graph whose vertex set is the set of points of
	the generalized quadrangle, and two distinct vertices are adjacent if they are collinear, that is,
	there is a line containing them.
\end{definition}


In this section we study the identifying codes of the collinearity graph of $\GQ(s,t)$ for
certain orders. This topic was studied in \cite{GravIdentCode} and \cite{IdCodesGeQuad}.
We summarize those known lower and upper bounds that we improve.

\begin{theorem}[\cite{IdCodesGeQuad} Proposition 4.6.]
	If $G$ is the collinearity graph of the generalized quadrangle
	$\mathcal U(4,q^2)$, which is of order $(q^2, q^3)$, and $q>2$, then
	\[\gamma^{ID}(G)\le 8q^2+q-5.\]
\end{theorem}

\begin{theorem}[\cite{IdCodesGeQuad} Proposition 4.8.]
	Let $G$ be the collinearity graph of the generalized quadrangle
	$\mathcal T_2^*(\mathcal O)^D$, which is of order $(q+1, q-1)$. If $\mathcal O$ is a
	regular	hyperoval and $q\ge4$, then
	\[\gamma^{ID}(G)\le6q+7.\]
\end{theorem}

\begin{theorem}[\cite{IdCodesGeQuad} Proposition 3.1.]
	If $G(s,t)$ is the collinearity graph of a generalized quadrangle $\GQ(s,t)$, then
	\[\gamma^{ID}(G(q^2,q^3))\ge3q^2+3, \textrm{ if } q\ge8,\]
	\[\gamma^{ID}(G(q,q^2))\ge3q+3, \textrm{ if } q\ge9.\]
\end{theorem}

First, we give improved upper bounds on the identifying number of the collinearity graphs of 
$\GQ(q^2, q^3)$ and $\GQ(q+1, q-1)$. These bounds depend only on the orders of the generalized
quadrangles, not on their particular constructions.

\begin{theorem}
If $G(s,t)$ is the collinearity graph of a generalized quadrangle $\GQ(s,t)$, then
\[\gamma^{ID}(G(q^2,q^3))\le6(q^2+1)+\frac{q^2+1}2=\frac{13q^2+13}2.\]
\[\gamma^{ID}(G(q+1,q-1))\le5(q+2)+\frac{q+1}2=\frac {11q+21}2,\]
\end{theorem}
\begin{proof}
First, let us compute the probability that a randomly chosen line $l$ (as a subset of points)
does not solve the condition $\{P,Q\}$.

Let $P$ and $Q$ be two collinear points. If the line $l$ is parallel to PQ, then the
points on $l$ the collinear with $P$ and $Q$ are different, thus $l$ solves the condition $\{P,Q\}$. If
$l$ goes through either $P$ or $Q$, but not both, then it solves the condition $\{P,Q\}$,
since if $P$ lies on $l$ then $P$ has $s$ neighbors on $l$ and $Q$ has only one. 
If $l=PQ$ then it does not solve $\{P,Q\}$, since $N[P]\cap l=N[Q]\cap l=l$.
If the line $l$ intersects the line $PQ$ at a point other than $P$ or $Q$ then $l$ has
the same adjacent point to $P$ and $Q$. Therefore
\[\Pr(l \textrm{ does not resolve } \{P,Q\})=\frac{(s-1)t+1}{st^2+st+t+1}
\le\frac1{t+1}.
\]

Let $P$ and $Q$ be two non-collinear points. Since a line $l$ that goes through $P$ or $Q$
solves $\{P,Q\}$ we have to count the lines that do not pass through $P$ or $Q$ and
have the same point collinear with both $P$ and $Q$. There are $t+1$ lines that go through
$P$, each of them has one point $R$ collinear with $Q$, and there are $t-1$ lines through
$R$ different from $PR$ and $QR$. Thus
\[\Pr(l \textrm{ does not resolve } \{P,Q\})=\frac{(t+1)(t-1)}{(st+1)(t+1)}
=\frac{t-1}{st+1}.
\]

Choose the lines $l_1, l_2, \dots, l_k$ independently with replacement, and let
$C=l_1\cup l_2\cup \dots\cup l_k$. Let
\[I_{\{P,Q\}}=
\begin{cases}
	1, & \text{if $C$ does not solve the condition  } \{P,Q\},\\
	0, & \text{otherwise}.
\end{cases}\]

\[\E(I_{\{P,Q\}})\le
\begin{cases}
	\left(\frac1{t+1}\right)^k, & \text{if } P,Q \text{ are collinear},\\
	\left(\frac{t-1}{st+1}\right)^k, & \text{otherwise}.
\end{cases}\]

Let $X$ denote the number of conditions $\{P,Q\}$ that are not solved by $C$.
\[\E(X)\le \sum_{\substack{\{P,Q\} \\ \text{collinear}}}\left(\frac1{t+1}\right)^k+
\sum_{\substack{\{P,Q\} \\ \text{non-collinear}}}\left(\frac{t-1}{st+1}\right)^k\]
\[=\frac{(st+1)(s+1)(t+1)s}{2}\left(\frac1{t+1}\right)^k
+\frac{(st+1)(s+1)s^2t}{2}\left(\frac{t-1}{st+1}\right)^k.\]

Let $s=q^2, t=q^3$, and $k=6$, then
\[\E(X)\le\frac{(q^5+1)(q^2+1)q^2}{2(q^3+1)^4}+\frac{(q^2+1)q^7(q^3-1)^6}{2(q^5+1)^5}.\]
Thus $\E(X)\le\frac{q^2+1}2$. Therefore there exist $6$ lines such that their union
leaves only at most $\frac{q^2+1}2$ unordered pairs of vertices unsolved.
Taking the union of these 6 lines and adding
one vertex from $N[P]\Delta N[Q]$ for each unsolved pair $\{P,Q\}$,
we get a separating set. One line is a dominating set,
thus this union is an identifying code. This proves the first statement of our theorem.

For the second statement let $s=q+1, t=q-1$, and $k=5$, then
\[\E(X)\le\frac{(q+1)(q + 2)}{2 q^2}+\frac{(q - 2)^5 (q - 1) (q + 1)^2 (q + 2)}{2 q^8}.\]
If $q\ge2$, then $\E(X)\le\frac{q+1}2$.
Therefore the union of $5$ suitably chosen lines and
$\frac{q+1}2$ points forms an identifying code.
\end{proof}

Next, we establish improved lower bounds for the cases $(q^2,q^3)$ and $(q,q^2)$, using the following lemma.

\begin{lemma}\label{LemmaGenGravLowBound}
If $G$ is the collinearity graph of a generalized quadrangle $\GQ(s,t)$, $C$ is an identifying
code, $p=|C|$, then for every natural number $m$,
\[m(st+1)(s+1)-\sum_{i=1}^{m-1}(m-i){p \choose i}\le p(st+s+1).\]
\end{lemma}

\begin{proof}
The graph $G$ has $(st+1)(s+1)$ vertices and every vertex has degree $st+s$. So by
using Proposition \ref{GeneralLowerBoundIdCodes} we get the formula to be proved.
\end{proof}

\begin{theorem}
If $G(s,t)$ is the collinearity graph of a generalized quadrangle $\GQ(s,t)$, then
\[\gamma^{ID}(G(q^2,q^3))\ge 4q^2-11q+1,\]
\[\gamma^{ID}(G(q,q^2))\ge 4q-6.\]
\end{theorem}
\begin{proof}
Let $C$ be an identifying code, and $p=|C|$. We use Lemma \ref{LemmaGenGravLowBound}.
Let $(s,t)=(q^2,q^3)$ and let $m=4$. Then
\[24(q^7+q^5+q^2+1)-p^3-3p^2-14p\le6p(q^5+q^2+1)\]
By substituting $p=4q^2-11q$, we get
\[2 q^6 + 552 q^5 + 1661 q^3 + 220 q + 24\le1524 q^4 + 419 q^2,\]
a contradiction if $q$ is positive.

Now let $(s,t)=(q,q^2)$ and let $m=4$, then
\[24(q^4+q^3+q+1)-p^3-3p^2-14p\le6p(q^3+q+1).\]
By substituting $p=4q-7$, we get
\[q^3 + 132 q^2 + 180\le217 q,\]
a contradiction if $q$ is positive.
\end{proof}

\section{Incidence graphs of generalized quadrangles}
\begin{definition}
	The \emph{point-line incidence graph} of a $\GQ(s,t)$ is the bipartite graph whose vertex
	set is the union of the set of points and the set of lines of the generalized quadrangle;
	a point $P$ and a line $l$ are adjacent if $P\in l$.
\end{definition}

In this section $C\subseteq\mathcal P\cup\mathcal L$ will denote an identifying code in 
the incidence graph of a generalized quadrangle. Let $\mathcal P_C$ and $\mathcal L_C$
denote the set of points and the set of lines of the identifying code $C$, that is,
$\mathcal P_C=C\cap\mathcal P$ and $\mathcal L_C=C\cap\mathcal L$.

\begin{proposition}\label{FirstConstructionGQBipartiteIdCodes}
	Let $P$ and $Q$ be two non-collinear points in $\GQ(s,t)$, where $s\ge3$.
	Let $X_1, X_2, \dots X_{t+1}$ be the points collinear with both $P$ and $Q$.
	Let $\mathcal P_C$ be the set of points
	collinear with $P$, $Q$ or $X_1$ except the points $P$, $Q$ and $X_1$.
If $a,b$ are distinct lines, then $N[a]\cap \mathcal P_C\ne N[b]\cap \mathcal P_C$,
every line is blocked by
at least two points of $\mathcal P_C$, and
	\[|\mathcal P_C|=3st+s-t-2.\]
\end{proposition}

\begin{proof}
	
	
	First we prove that every line $l$ is blocked by at least two points.
	If $P$, $Q$
	or $X_1$ lies on $l$, then $l$ is blocked by at least $s-1\ge2$ points. Assume that none of
	$P$, $Q$, $X_1$ lies on $l$. Then either $l$ has different points collinear 
	with $P$ and $Q$ or $l$ goes through $X_i$ ($i\ge2$). In the latter case, $l$ has a
	collinear point with $X_1$, too.
	
	Since any two distinct lines $a$ and $b$ meet in at most one point, the double blocking
	assertion implies that there is a point $A\in a\cap\mathcal P_C$ such that $A\notin b$,
	and hence $N[a]\cap \mathcal P_C\ne N[b]\cap \mathcal P_C$.
\end{proof}

In the following construction we denote the set of lines through a point $P$ by $[P]$.
\begin{proposition}\label{SecondConstructionGQBipartiteIdCodes}
Let $P$ and $Q$ be two non-collinear points in $\GQ(s,t)$, where $s\ge2$.
Let $X_1, X_2, \dots X_{t+1}$ denote the points collinear with both $P$ and $Q$.
For each odd $i\le t$ let $Y_{i,1}, Y_{i,2}, \dots, Y_{i,t-1}$ denote the points collinear
to both $X_i$ and $X_{i+1}$ different from $P$ and $Q$. If $t$ is even, then let
$Y_{t+1,1}, Y_{t+1,2}, \dots, Y_{t+1,t-1}$ denote points from different lines in
$[X_{t+1}]\setminus\{PX_{t+1}, QX_{t+1}\}$. Let $\mathcal P_C$ be the set of points
collinear with $P$ or $Q$ and the points $Y_{i,j}$.
If $a,b$ are distinct lines, then $N[a]\cap \mathcal P_C\ne N[b]\cap \mathcal P_C$,
every line is blocked by
at least two points of $\mathcal P_C$, and
	\[|\mathcal P_C|\le2st+2s-t-1+\left\lceil \frac{t+1}2 \right\rceil(t-1).\]
\end{proposition}

\begin{proof}
	A line $l$ is blocked by at least two points:
	If $P$ or $Q$ lies on $l$, then $l$ is blocked by at least $s\ge2$ points. If
	neither $P$ nor $Q$ lies on $l$, then either $l$ has different collinear points
	with $P$ and $Q$ or $l$ goes through $X_i$. In the latter case
	there is a point $Y_{i,j}$ or $Y_{i-1,j}$ on $l$.
	
	As in the proof of the preceding proposition, $\mathcal P_C$ separates lines, since
	it is a double blocking set.
\end{proof}

\begin{proposition}
	If $\mathcal P_C$ is one of the constructions given in Proposition
	\ref{FirstConstructionGQBipartiteIdCodes} and Proposition
	\ref{SecondConstructionGQBipartiteIdCodes} and $\mathcal L_C$ is the dual construction
	of one of them, then $C=\mathcal P_C\cup\mathcal L_C$ is an identifying code.
\end{proposition}
\begin{proof}
	We have shown that for both constructions $N[u]\cap C\ne N[v]\cap C$ if $u$ and $v$ are distinct
	points or distinct lines.
	Let $l$ be a line and $R$ be a point. Then $N[l]\cap C$ contains at least two
	points but $N[R]\cap C$ contains at most one point, and hence $N[l]\cap C\ne N[R]\cap C$.
\end{proof}

\begin{theorem}\label{LowerBoundGQIncGraphIdNumber} If $G$ is the incidence graph of $\GQ(s,t)$, then
	\[\gamma^{ID}(G)\ge 4\frac{(s+1)(st+1)(t+1)}{(s+3)(t+3)-4}.\]
\end{theorem}
\begin{proof}
	Let $C$ be an identifying code.
	Let $L_1$ denote the set of outer lines blocked by one point of $C$.
	Different lines of $L_1$ are blocked by different points, thus
	\[|L_1|\le|\mathcal P_C|.\]
	Let $L_2$ denote the set of outer lines blocked by at least two points. Then
	\[|\mathcal L\setminus \mathcal L_C|=|\mathcal L|-|\mathcal L_C|=|L_1|+|L_2|
	\le |\mathcal P_C|+|L_2|,\]
	and by rearranging
	\[|L_2|\ge|\mathcal L|-|\mathcal L_C|-|\mathcal P_C|.\]
	By double counting the set
	\[\{(P,l)\in\mathcal P\times\mathcal L \ : \ P\in\mathcal P_C,
	P\in l, |l\cap\mathcal P_C|\ge2\},\]
	we get
	\[2(|\mathcal L|-|\mathcal L_C|-|\mathcal P_C|)\le |\mathcal P_C|(t+1)\]
	By rearranging and by duality we get the system of inequalities:
	\[\begin{cases}
	(t+3)|\mathcal P_C|+2|\mathcal L_C|\ge 2|\mathcal L|\\
	2|\mathcal P_C|+(s+3)|\mathcal L_C|\ge 2|\mathcal P|.
	\end{cases}\]
	Multiplying the first one by $(s+1)$ and the second by $(t+1)$, and adding
	the resulting expressions we get
	\[(st+3s+3t+5)(|\mathcal P_C|+|\mathcal L_C|)\ge 2(s+1)|\mathcal L|+2(t+1)|\mathcal P|\]
	Finally by dividing the inequality by $(st+3s+3t+5)$
	\[|C|=|\mathcal P_C|+|\mathcal L_C|\ge
	2\frac{(s+1)|\mathcal L|+(t+1)|\mathcal P|}{st+3s+3t+5}\]
	\[=2\frac{(s+1)(st+1)(t+1)+(t+1)(st+1)(s+1)}{st+3s+3t+5}.\]
\end{proof}

\begin{theorem}
	If $G$ is the incidence graph of $\GQ(q,q)$ and $q\ge2$, then
	\[4 q^2 - 16 q - \frac{416}{q+5} + 84\le\gamma^{ID}(G)\le4q^2+2\left\lceil \frac{q+1}2 \right\rceil(q-1)+2q-2.\]
	If $G$ is the incidence graph of $\GQ(q-1,q+1)$ or $\GQ(q+1,q-1)$ and $q\ge3$, then
	\[\frac{4q^3(q+2)}{q^2+6q+4}\le\gamma^{ID}(G)\le4q^2+2\left\lceil \frac q2 \right\rceil(q-1)+3q-6.\]
	If $G$ is the incidence graph of $\GQ(q,q^2)$ or $\GQ(q^2,q)$ and $q\ge3$, then
	\[4\frac{(q+1)(q^3+1)(q^2+1)}{(q+3)(q^2+3)-4}\le\gamma^{ID}(G)
	\le5q^3+q^2+\left\lceil \frac{q+1}2 \right\rceil(q-1)-3.\]
	If $G$ is the incidence graph of $\GQ(q^2,q^3)$ or $\GQ(q^3,q^2)$ and $q\ge2$, then
	\[4\frac{(q^2+1)(q^5+1)(q^3+1)}{(q^2+3)(q^3+3)-4}\le\gamma^{ID}(G)\le5q^5+\left\lceil \frac{q^2+1}2 \right\rceil(q^2-1)+q^3-3.\]
\end{theorem}

\begin{proof}
	In each case, we obtain an identifying code by taking the union of a point set arising from
	one of the constructions in Proposition \ref{FirstConstructionGQBipartiteIdCodes} and
	\ref{SecondConstructionGQBipartiteIdCodes} and a line set obtained by dualizing one of these
	constructions. The choice of the construction depends on the parameters $(s,t)$, as specified below.
	\begin{itemize}
		\item For $(s,t)=(q,q)$, $(q-1,q+1)$, and $(q+1,q-1)$, we take the point set from Proposition
			\ref{SecondConstructionGQBipartiteIdCodes} and the dual of the same construction as line set.
		\item For $(s,t)=(q,q^2)$, and $(q^2,q^3)$, we take the point set from Proposition
			\ref{FirstConstructionGQBipartiteIdCodes} and the dual of the point set constructed in
			Proposition \ref{SecondConstructionGQBipartiteIdCodes} as line set.
		\item For $(s,t)=(q^2,q)$, and $(q^3,q^2)$, we interchange the roles of the two constructions.
	\end{itemize}
	In each case, the union of the resulting point set and line set forms an identifying code.
	In all cases, we use Theorem \ref{LowerBoundGQIncGraphIdNumber} to get the lower bound.
	The stated bounds follow from straightforward calculations.
\end{proof}


\begin{thebibliography}{99}
	

\bibitem{MetDimAffBiaffGenQuad}
D. Bartoli, T. H\'eger, G. Kiss and M. Tak\'ats,
\newblock On the metric dimension of affine planes, biaffine planes and generalized quadrangles,
\newblock \emph{Australas. J. Combin.}
72 (2018), 226--248.


\bibitem{Goldberg} 
F.~Goldberg, D.~Rajendraprasad, R.~Mathew,
\newblock Domination in designs,
\newblock \emph{arXiv preprint}
arXiv:1405.3436, 2014.


\bibitem{GravIdentCode} 
S. Gravier, A. Parreau, S. Rottey, L. Storme, É. Vandomme,
\newblock Identifying codes	in vertex-transitive graphs and strongly regular graphs,
\newblock \emph{Electron. J. Combin.}, 22: \#P4.6, 2015.


\bibitem{HLH}  
T. H\'eger, L. Hern\'andez Lucas,
\newblock Dominating sets in finite generalized quadrangles,
\newblock \emph{Ars Mathematica Contemporanea},
19(1), 61--76, 2020.

\bibitem{HN}  
T.~H\'eger, Z.~L.~Nagy,
\newblock Dominating sets in projective planes.
\newblock \emph{Journal of Combinatorial Designs},
25(7), 293--309, 2017.


\bibitem{IdCodesGeQuad}
T. H\'eger, G. Kiss, A. Nakić and L. Storme
Identifying codes for generalized quadrangles,
\newblock \emph{J. Geom.}
115(9) (2024).




\bibitem{IdCodesKapr}
M. G. Karpovsky, K. Chakrabarty, L. B. Levitin,
\newblock On a new class of codes for identifying vertices in graphs,
\newblock \emph{IEEE Trans. Inf. Theory},
44(2) (1998), 599--611.



\bibitem{KissSzonyiBook}
G. Kiss, T. Sz\H onyi.
\newblock Finite Geometries.
\newblock \emph{Chapman and Hall/CRC},
2019.


\end{thebibliography}
\end{document}